\documentclass[12pt,reqno]{amsart}
\usepackage{amsmath,amsfonts,amssymb,amsthm,amscd,amsbsy,mathtools}
\usepackage[dvipsnames,svgnames,x11names]{xcolor}
\usepackage{geometry}
\usepackage[pagebackref]{hyperref}
\usepackage{bookmark}
\hypersetup{
  colorlinks=true,breaklinks=true,
  linkcolor=Fuchsia,citecolor=ForestGreen,urlcolor=NavyBlue,
  pdfauthor={Liang Huang and Yan Yu},
  pdftitle={Sharp discrete fractional integrals and improving estimates for averages along higher powers}
}
\theoremstyle{plain}
\newtheorem{theorem}{Theorem}[section]
\newtheorem{corollary}{Corollary}[section]
\newtheorem{lemma}{Lemma}[section]
\newtheorem{proposition}{Proposition}[section]
\numberwithin{equation}{section}
\allowdisplaybreaks
\newcommand{\Z}{\mathbb Z}
\newcommand{\T}{\mathbb T}
\newcommand{\R}{\mathbb R}
\newcommand{\eps}{\varepsilon}
\newcommand{\ind}{\mathbf 1}
\newcommand{\dd}{\,d}
\newcommand{\pair}[2]{\langle #1,#2\rangle}
\newcommand{\dy}{\mathcal D}
\newcommand{\E}{\ind_E}
\newcommand{\F}{\ind_F}
\newcommand{\dist}[1]{\left\|#1\right\|_{\T}}

\newcommand{\NN}{\mathbb N}

\newcommand{\Q}{\mathbb Q}
\newcommand{\norm}[1]{\left\|#1\right\|}
\begin{document}
\title[Discrete fractional integrals and averages along higher powers]
{Sharp discrete fractional integrals and improving estimates
 for averages along higher powers}

\author{Liang Huang}
\author{Yan Yu}
\address{Liang Huang, Yan Yu:
  School of Science,
  Xi'an University of Posts and Telecommunications,
  Xi'an, Shaanxi 710121, China}
\email{lhuang@xupt.edu.cn, yanyu\_610@163.com}

\date{}

\begin{abstract}
In this paper, we characterize the strong, weak and restricted weak type estimates
for discrete fractional integrals along the powers $m^k$ for every
integer $k\ge4$. We also determine the sharp $\ell^p$-improving
bounds for the corresponding finite averages. In particular, the norm
from $\ell^{(2k-1)/k}$ to $\ell^{(2k-1)/(k-1)}$ is comparable to
$N^{-k/(2k-1)}$, with no logarithmic loss. Our proof combines a
representation estimate of Davidson and Wooley with a count of
alternating walks and the Hardy--Littlewood circle method.



\end{abstract}
\maketitle

\section{Introduction}

The connection between harmonic analysis on $\R$ and on $\Z$ goes
back to the work of M.~Riesz \cite{Riesz} on the Hilbert transform.
Calder\'on and Zygmund \cite{CZ} showed how to pass from continuous
singular integrals to a class of discrete convolution operators.
For averages over polynomial sequences the distribution of the shifts
among residue classes also enters the problem. Bourgain
\cite{Bourgain2,Bourgain3,Bourgain4} introduced the Hardy--Littlewood
circle method into the study of discrete maximal operators and pointwise
ergodic theorems along arithmetic sequences.

Stein and Wainger \cite{SW1} studied the discrete fractional integral
\[
 I_{k,\lambda}f(n)=\sum_{m=1}^{\infty}\frac{f(n-m^k)}{m^\lambda},
 \qquad n\in\Z,\quad 0<\lambda<1,
\]
where $k\ge2$ is an integer. They applied the circle method to the
formal Fourier multiplier $\sum_{m\ge1}m^{-\lambda}e^{-2\pi i m^k\alpha}$.
For squares, analytic interpolation and estimates for the number
of representations of an integer as a difference of squares led
to further progress. The work of Stein and Wainger \cite{SW1,SW2},
Oberlin \cite{O} and Ionescu and Wainger \cite{IW} gives the following
characterization.

\medskip
\noindent\textbf{Theorem A.}
Let $0<\lambda<1$ and $1\le p,q\le\infty$.
Then $I_{2,\lambda}:\ell^p(\Z)\to\ell^q(\Z)$ is bounded if and only if
\[
\begin{aligned}
\text{\rm(i)}\quad &\frac1q\le\frac1p-\frac{1-\lambda}{2},\\
\text{\rm(ii)}\quad &\frac1q<\lambda,\qquad \frac1p>1-\lambda.
\end{aligned}
\]

A related higher-dimensional problem includes the linear shift
alongside a quadratic form. For positive definite quadratic forms
$Q_1,Q_2$ in $d$ variables with integer coefficients, Pierce
\cite{Pierce1} considered
\[
 \mathcal R_\lambda f(n,t)=
 \sum_{m\in\Z^d\setminus\{0\}}
 \frac{f(n-m,t-Q_1(m))}{Q_2(m)^{d\lambda/2}},
 \qquad(n,t)\in\Z^d\times\Z .
\]
The following statement uses the corrected range in \cite{Pierce1}.

\medskip
\noindent\textbf{Theorem B} (\cite{Pierce1}).
Let $\lambda_d=0$ for $d=1,2$ and $\lambda_d=d/(2d+2)$ for $d\ge3$.
For $\lambda_d<\lambda<1$ and $1\le p,q\le\infty$,
$\mathcal R_\lambda:\ell^p(\Z^{d+1})\to\ell^q(\Z^{d+1})$
is bounded if and only if
\[
 \begin{aligned}
 \text{\rm(i)}\quad &\frac1q\le\frac1p-\frac{d}{d+2}(1-\lambda),\\
 \text{\rm(ii)}\quad &\frac1q<\lambda,\qquad \frac1p>1-\lambda.
 \end{aligned}
\]

We return to the one-dimensional problem and increase the degree
of the monomial. The conjecture arising from the work of Stein and
Wainger \cite{SW1}, stated explicitly by Pierce
\cite[Conjecture~1]{Pierce}, predicts that $I_{k,\lambda}$ maps
$\ell^p(\Z)$ to $\ell^q(\Z)$ boundedly if and only if
\begin{equation}\label{conjecture}
 \frac1q\le\frac1p-\frac{1-\lambda}{k},\qquad
 \frac1p>1-\lambda,\qquad \frac1q<\lambda .
\end{equation}
Stein and Wainger \cite{SW1}, Carro \cite{C} and Pierce \cite{Pierce}
related multiplier estimates to mean values of Weyl sums. In particular,
Hypothesis $K^*$ concerns the mean square of the number of ways to
write an integer as a sum of $k$ positive $k$th powers.
Kim \cite{Kim} used a different counting problem involving alternating
sums of polynomial values. For the higher powers considered here, we need
a bound for the number of representations of each fixed integer
by an alternating sum. We can allow an exceptional set provided
that a single polynomial describes it for all right-hand sides.

For an integer $k\ge4$, put
\[
 \Phi_k(\boldsymbol m)=m_1^k-m_2^k+\cdots+(-1)^{k-1}m_k^k .
\]

\medskip
\noindent\textbf{Theorem C} (\cite{DW}).
For every $\eta>0$ there is a nonzero polynomial
$H\in\Q[X_1,\ldots,X_k]$, depending only on $k$ and $\eta$,
such that, uniformly in $M\ge1$ and $h\in\Z$,
\begin{equation}\label{block}
 \#\{\boldsymbol m\in[1,M]^k\cap\Z^k:
 \Phi_k(\boldsymbol m)=h,\ H(\boldsymbol m)\ne0\}
 \lesssim_{k,\eta} M^\eta .
\end{equation}

\medskip
To obtain this form of the estimate, take the coefficients
$a_j=(-1)^{j-1}$ in \cite[Section~3]{DW} and an integer $d\ge2$
with $2/d\le\eta$. The result applies to both signs and the same
polynomial works for all right-hand sides. The hypothesis of
\cite[Lemma~4.1]{DW} is weak Bombieri--Lang over $\Q$.
In version~2, Davidson and Wooley state this as
\cite[Theorem~1.1]{DW} and deduce it from \cite[Theorem~C(i)]{Vojta}
by taking both fields equal to $\Q$ and the boundary empty.
Indeed, the rational points outside a proper closed set are then
finite, so they are not Zariski dense on a positive-dimensional
irreducible variety. Our argument uses \eqref{block} as its only
input from these two preprints.

To state the operator bounds, we work on $\Z$
with counting measure, write $\NN=\{1,2,\ldots\}$ and use the convention
$1/r+1/r'=1$ with $1/\infty=0$. For $k\ge3$ define
\begin{equation}\label{operator}
 J_{k,\lambda}f(n)=\sum_{m\in\Z\setminus\{0\}}
       \frac{f(n-m^k)}{|m|^\lambda},\qquad
 A_{k,N}f(n)=\frac1N\sum_{m=1}^{N}f(n-m^k).
\end{equation}
For $Rf(n)=f(-n)$, separating the positive and negative indices gives
\begin{equation}\label{parity}
 J_{k,\lambda}=
 \begin{cases}
  2I_{k,\lambda},& k\ \text{even},\\
  I_{k,\lambda}+RI_{k,\lambda}R,& k\ \text{odd}.
 \end{cases}
\end{equation}
Positivity also gives $|I_{k,\lambda}f|\le J_{k,\lambda}|f|$.
Consequently, $J_{k,\lambda}$ and $I_{k,\lambda}$ have the same
strong, weak and restricted weak type ranges. Here
\[
 \norm g_{\ell^{q,\infty}}=\sup_{\alpha>0}
 \alpha\,\#\{n\in\Z:|g(n)|>\alpha\}^{1/q}\quad (1\le q<\infty),
 \qquad \ell^{\infty,\infty}=\ell^\infty.
\]
Restricted weak type means that the weak type inequality holds for
indicators of finite sets.

Before turning to higher powers, we recall our results for cubes.

\medskip
\noindent\textbf{Theorem D} (\cite{HY}).
Let $0<\lambda<1$ and $1\le p,q\le\infty$.

\smallskip
\noindent\textup{(1)} The operator $I_{3,\lambda}$ is of strong type
$(p,q)$ if and only if
\[
 \frac1q\le\frac1p-\frac{1-\lambda}{3},\qquad
 \frac1p>1-\lambda,\qquad \frac1q<\lambda .
\]
Under the same scaling condition, weak type holds if and only if
$1/p>1-\lambda$ and $1/q\le\lambda$, and restricted weak type holds
if and only if $1/p\ge1-\lambda$ and $1/q\le\lambda$.
The same characterizations hold for $J_{3,\lambda}$.

\smallskip
\noindent\textup{(2)} For $N\in\NN$ and $1\le p\le q\le\infty$,
\[
 \norm{A_{3,N}}_{\ell^p\to\ell^q}
 \approx_{p,q}N^{-\min\{3(1/p-1/q),\,1/p,\,1/q'\}}.
\]

\medskip
At $(p,q)=(5/3,5/2)$, the cubic fractional integral $I_{3,2/5}$
is of restricted weak type but fails to be of weak type. At the
same exponents the cubic average satisfies the strong estimate
\[
 \norm{A_{3,N}}_{\ell^{5/3}\to\ell^{5/2}}\approx N^{-3/5}.
\]

The proof of Theorem~D in \cite{HY} combines a mixed mean value
estimate of Kawada and Wooley with the Hardy--Littlewood circle
method. For higher powers, we obtain the preliminary incidence
estimate by counting alternating walks. At each step we exclude
only a bounded number of labels, so that the completed walks satisfy
the nonvanishing condition in Theorem~C. We then use the circle
method to remove the resulting $N^\eps$ loss.

\newpage
Our two main theorems extend Theorem~D to every integer $k\ge4$.
We first establish \eqref{conjecture} and characterize the weak
and restricted weak type ranges.

\begin{theorem}\label{frac}
\upshape
Let $k\ge4$ be an integer, $0<\lambda<1$ and $1\le p,q\le\infty$.

\smallskip
\noindent (1) The operator $J_{k,\lambda}$ is of strong type $(p,q)$
if and only if
\begin{align}
 &\frac1q\le\frac1p-\frac{1-\lambda}{k},\label{scale}\\
 &\frac1p>1-\lambda,\qquad\frac1q<\lambda.\notag
\end{align}

\noindent (2) The operator $J_{k,\lambda}$ is of weak type $(p,q)$
if and only if \eqref{scale} holds and
\[
 \frac1p>1-\lambda,\qquad \frac1q\le\lambda.
\]

\noindent (3) The operator $J_{k,\lambda}$ is of restricted weak type
$(p,q)$ if and only if \eqref{scale} holds and
\[
 \frac1p\ge1-\lambda,\qquad \frac1q\le\lambda.
\]
\end{theorem}

On the line of equality in \eqref{scale}, the two strict side
conditions are compatible precisely when $\lambda>\lambda_*$, where
\begin{equation}\label{threshold}
 \lambda_*=\frac{k-1}{2k-1},\qquad
 p_k=\frac{2k-1}{k},\qquad q_k=\frac{2k-1}{k-1}=p_k'.
\end{equation}
At $\lambda=\lambda_*$, the only admissible pair on that line for
restricted weak type is $(p_k,q_k)$. Weak type fails at this pair.

The same exponents arise for finite averages. Han, Kova\v{c}, Lacey,
Madrid and Yang \cite[Theorem~1.9]{H} obtained the decay
$N^{-k(2/p-1)}$ on the duality line $q=p'$ for
$2-2/(k^2+k+1)<p\le2$. See also Glidewell \cite{G} for the
connection with averages along the moment curve. For the monomial
$m^k$ we obtain the full range down to $p_k=2-1/k$, including
the endpoint.

\begin{theorem}\label{av}
\upshape
Let $k\ge4$ be an integer. For $N\in\NN$ and $1\le p\le q\le\infty$,
\begin{equation}\label{norm}
 \norm{A_{k,N}}_{\ell^p\to\ell^q}
 \approx_{k,p,q} N^{-\min\{k(1/p-1/q),\,1/p,\,1/q'\}}.
\end{equation}
In particular,
\[
 \norm{A_{k,N}}_{\ell^{p_k}\to\ell^{q_k}}\approx_k N^{-k/(2k-1)} .
\]
\end{theorem}

For $k=4$, the average maps $\ell^{7/4}$ to $\ell^{7/3}$ with norm
comparable to $N^{-4/7}$. For $k=5$ the corresponding exponents
are $9/5$ and $9/4$ and the norm is comparable to $N^{-5/9}$.
The distinction between the two theorems is already visible on a
single dyadic interval. When $N\le m<2N$, the bound for the unnormalized sum
at $(p_k,q_k)$ is $O(N^{\lambda_*})$, while the weight
$m^{-\lambda_*}$ is comparable to $N^{-\lambda_*}$. Summing the
resulting constant bounds gives no control of $I_{k,\lambda_*}$.
We therefore retain the cardinalities of both sets in the estimate
for each dyadic interval.

In Section~\ref{incsection} we count alternating walks, and in
Section~\ref{circle} we use the circle method to complete the proof
of Proposition~\ref{twoscale}. We use the resulting estimate twice. In
Section~\ref{sum} we fix two sets and sum over dyadic scales to
prove Theorem~\ref{frac}. In Section~\ref{avsec} we fix the scale
and sum over the sizes of two sets to prove Theorem~\ref{av}.

\section{The incidence estimate}\label{incsection}

Write $\pair{f}{g}=\sum_{n\in\Z}f(n)\overline{g(n)}$ and
$\dy=\{2^j:j=0,1,\ldots\}$. We shall use
\[
 s=\frac1{p_k}=\frac{k}{2k-1},\qquad
 1-s=\lambda_*,\qquad \beta=s-\frac12=\frac1{2(2k-1)} .
\]
Implicit constants may depend on $k$ throughout.
For finite nonempty sets $E,F\subset\Z$, write
\[
 a=\min\{|E|,|F|\},\qquad b=\max\{|E|,|F|\},\qquad P=|E||F|=ab.
\]
For $N\in\NN$ let
\[
 T_N f(n)=\sum_{N\le m<2N} f(n-m^k),\qquad
 L_N=L_N(E,F)=\pair{T_N\E}{\F}.
\]
Thus $L_N$ counts pairs $(u,v)\in E\times F$ for which
$v-u=m^k$ with $N\le m<2N$. Each pair determines at most one positive
integer $m$, and each $m$ contributes at most $a$ pairs. Hence
\begin{equation}\label{trivial}
 L_N=\sum_{N\le m<2N}|(E+m^k)\cap F|
 \le\min\{P,Na\}\le\min\{P,NP^{1/2}\}.
\end{equation}
The following estimate is the main step in both proofs.

\begin{proposition}\label{twoscale}
Set $\delta=(k-2)/(6k(2k-1))$ and
$\rho(u)=\min(u,u^{-1})^\delta$ for $u>0$. Then
\begin{equation}\label{two}
 L_N\lesssim_k N^{1-s}P^s W_N(P),\qquad
 W_N(P)=\rho(P/N)+\rho(P/N^{2k}).
\end{equation}
\end{proposition}

Both scales in \eqref{two} are necessary. If $E=\{0\}$ and
$F=\{m^k:N\le m<2N\}$, then $P=N$ and $L_N=N$. If
$E=F=[1,2(2N)^k]\cap\Z$, then $P\asymp_k N^{2k}$ and
$L_N\asymp_k N^{k+1}$. In each case $L_N$ has order $N^{1-s}P^s$.
We first obtain a bound with a small loss at the larger scale.

\subsection{Counting alternating walks}

\begin{proposition}\label{walk}
For every $\eps>0$,
\begin{equation}\label{walkbound}
 L_N\lesssim_{k,\eps} (NP)^{1/2}+N^\eps P^{(k+1)/(2k)} .
\end{equation}
\end{proposition}

\begin{proof}
The map $(u,v)\mapsto(-v,-u)$ leaves the difference $v-u$ unchanged.
Thus $L_N(E,F)=L_N(-F,-E)$ and we may assume $|E|=a\le b=|F|$.
Construct a bipartite graph on disjoint copies of $E$ and $F$. An edge
joins $u\in E$ to $v\in F$ if $v-u=m^k$ for some $N\le m<2N$.
Label the edge by $m$. The labels at any fixed vertex are distinct.

\smallskip\noindent
\emph{Reduction to a graph with many edges at each vertex.}
Put $L=L_N$. Choose $H$ in Theorem~C with $\eta=k\eps$ and write
$D=\max\{1,\deg H\}$. If $L\le8Db$, then \eqref{trivial} implies
\[
 L^2\le(8Db)(Na)=8DNP.
\]
This gives the first term of \eqref{walkbound} with no loss in $N$.
Suppose $L>8Db$. Successively remove vertices whose current degrees
are below $L/(4a)$ on the $E$ side or $L/(4b)$ on the $F$ side.
The total number of deleted edges is at most
\[
 a\,\frac L{4a}+b\,\frac L{4b}=\frac L2 .
\]
Fix a remaining vertex $u_0$ on the $E$ side.

\smallskip\noindent
\emph{Avoiding the exceptional hypersurface.}
Starting at $u_0$, construct walks of length $k$ in the remaining
graph. We allow repeated vertices. At the $j$th step we choose $m_j$
so that
\begin{equation}\label{special}
 H_j(X_{j+1},\ldots,X_k)
 =H(m_1,\ldots,m_j,X_{j+1},\ldots,X_k)\not\equiv0 .
\end{equation}
Initially $H_0=H\not\equiv0$. If $H_{j-1}\not\equiv0$, expand it as
\[
 H_{j-1}=\sum_\nu h_\nu(X_j)X_{j+1}^{\nu_{j+1}}\cdots X_k^{\nu_k}.
\]
At least one coefficient $h_\nu$ is a nonzero polynomial of degree at
most $D$. For $j=k$ take $H_{k-1}$ itself. Discard the labels that
annul this coefficient. This removes at most $D$ incident edges,
independently of the preceding choices. Since $L>8Db$ and $a\le b$,
the number of
available choices is bounded below by
\[
 \begin{cases}
 L/(4a)-D\ge L/(8a), & j\ \text{odd},\\
 L/(4b)-D\ge L/(8b), & j\ \text{even}.
 \end{cases}
\]
 Induction in
\eqref{special} gives $H_k=H(\boldsymbol m)\ne0$ for every completed walk.

\smallskip\noindent
\emph{Counting walks with a fixed endpoint.}
If the successive vertices are $u_0,u_1,\ldots,u_k=z$, then
\[
 u_j-u_{j-1}=(-1)^{j-1}m_j^k,\qquad
 z-u_0=\Phi_k(\boldsymbol m).
\]
Conversely, $u_0$ and the ordered labels determine all vertices.
By Theorem~C with $M=2N$ and $h=z-u_0$, at most
$O_{k,\eps}(N^{k\eps})$ of the retained walks end at any given $z$.

If $k=2r$, the terminal vertex belongs to the $E$ side. Comparing the
number of choices at each step with the bound for each endpoint gives
\[
 \left(\frac L{8a}\right)^r\left(\frac L{8b}\right)^r
 \lesssim_{k,\eps} aN^{k\eps}.
\]
Since $a\le P^{1/2}$, it follows that
\[
 L^k\lesssim_{k,\eps}N^{k\eps}P^{k/2}a
 \le N^{k\eps}P^{(k+1)/2}.
\]
If $k=2r+1$, the terminal vertex belongs to the $F$ side, and we get
\[
 \left(\frac L{8a}\right)^{r+1}\left(\frac L{8b}\right)^r
 \lesssim_{k,\eps} bN^{k\eps}.
\]
In this case $L^k\lesssim_{k,\eps}N^{k\eps}(ab)^{r+1}
=N^{k\eps}P^{(k+1)/2}$. Taking $k$th roots proves the result.
\end{proof}

For instance, when $k=4$ we count solutions of
$m_1^4-m_2^4+m_3^4-m_4^4=z-u_0$ outside the exceptional set.
This gives $L_N\lesssim_\eps(NP)^{1/2}+N^\eps P^{5/8}$.
In general, put $\alpha_0=(k+1)/(2k)-s=(k-1)/(2k(2k-1))$.
Dividing \eqref{walkbound} by $N^{1-s}P^s$ gives
\begin{equation}\label{prelimratio}
 \frac{L_N}{N^{1-s}P^s}\lesssim_\eps
 (N/P)^\beta+N^\eps(P/N^{2k})^{\alpha_0}.
\end{equation}
If $P\le N^{2k-\kappa}$ with $\kappa>0$, we may take
$\eps=\kappa\alpha_0/2$. At $P=N^{2k}$ the second term is still
$N^\eps$. We next obtain a complementary estimate for this range.

\section{The circle method and removal of the loss}\label{circle}

Write $e(x)=e^{2\pi ix}$ and $\T=\R/\Z$. The aim of this section
is to prove the following estimate and combine it with \eqref{walkbound}.
\begin{proposition}\label{fourier}
Let $\sigma=2^{1-k}/16$. Then
\begin{equation}\label{analytic}
 L_N\lesssim_k N^{1/3}P^{1/2+1/(3k)}+N^{1-\sigma}P^{1/2}.
\end{equation}
\end{proposition}

\subsection{Summation over reduced numerators}
For integers $h,c$ and $r\ge1$, define
\[
 G(c,r)=\frac1r\sum_{v\bmod r}e(-cv^k/r),\qquad
 C_r(h)=\sum_{c\bmod r}^{*}G(c,r)e(ch/r),
\]
where the star restricts the sum to reduced classes. At $r=1$ both
sums equal one.
\begin{lemma}\label{complete}
For $(c,r)=1$ and every $\xi>0$,
\begin{equation}\label{completebounds}
 |G(c,r)|\lesssim_k r^{-1/k},\qquad
 \sup_{h\in\Z}\sum_{r\le X}|C_r(h)|\lesssim_{k,\xi} X^{1+\xi}
 \quad (X\ge1).
\end{equation}
\end{lemma}
\begin{proof}
We first prove the bound for $G$. If $(r_1,r_2)=1$, choose
$\bar r_2r_2\equiv1\pmod{r_1}$ and $\bar r_1r_1\equiv1\pmod{r_2}$.
The Chinese remainder theorem gives
\[
 G(c,r_1r_2)=G(c\bar r_2,r_1)G(c\bar r_1,r_2).
\]
It suffices to bound the factors at prime powers with constant one
outside a finite set of primes depending on $k$.

For $p\nmid c$ and $u\in\mathbb F_p^\times$, the number of solutions
of $v^k=u$ is $\sum_{\chi^k=1}\chi(u)$ by character orthogonality.
The principal character contributes $-1$ to the unnormalized sum
over units and cancels the term $v=0$. For a nonprincipal character
$\chi$, the substitution $u=zw$ gives
\begin{align*}
 \left|\sum_{u\in\mathbb F_p^\times}\chi(u)e(-cu/p)\right|^2
 &=\sum_{z\in\mathbb F_p^\times}\chi(z)
      \sum_{w\in\mathbb F_p^\times}e(-cw(z-1)/p)\\
 &=(p-1)-\sum_{z\ne0,1}\chi(z)=p.
\end{align*}
There are at most $k-1$ such characters with $\chi^k=1$, so
$|G(c,p)|\le(k-1)p^{-1/2}$.

For $\ell\ge2$ write $\tau=v_p(k)$. If $\ell\ge2\tau+2$ then
$2(\ell-\tau-1)\ge\ell$. The binomial formula gives
\[
 (v+jp^{\ell-\tau-1})^k
 \equiv v^k+j(k/p^\tau)v^{k-1}p^{\ell-1}\pmod{p^\ell}.
\]
Translation by $jp^{\ell-\tau-1}$ permutes the units. Averaging over
$0\le j<p$ therefore annihilates their contribution, since
$p\nmid c(k/p^\tau)v^{k-1}$ for each unit $v$. Substituting $v=pu$
in the remaining sum yields, for $\ell\ge2\tau+2$,
\[
 G(c,p^\ell)=
 \begin{cases}
 p^{-1},&\ell\le k,\\
 p^{-1}G(c,p^{\ell-k}),&\ell>k.
 \end{cases}
\]
For all sufficiently large $p$ we have $\tau=0$ and
$(k-1)p^{-1/2}\le p^{-1/k}$. Induction gives
$|G(c,p^\ell)|\le p^{-\ell/k}$ for these primes.
For each remaining prime, the finitely many initial values are bounded
by one and the recurrence gives the same estimate up to a constant
depending on $p,k$. The product of these constants depends only on $k$.

For the second estimate put $R_r(h)=\#\{v\bmod r:v^k\equiv h\pmod r\}$.
By orthogonality,
\[
 R_r(h)=\frac1r\sum_{c\bmod r}\sum_{v\bmod r} e(c(h-v^k)/r)
       =\sum_{c\bmod r}G(c,r)e(ch/r).
\]
If $c/r=c_0/d$ in lowest terms, then $G(c,r)=G(c_0,d)$ by
periodicity. Grouping the terms by $d$ and applying M\"obius inversion
gives
\[
 R_r(h)=\sum_{d\mid r} C_d(h),\qquad
 C_r(h)=\sum_{d\mid r}\mu(r/d)R_d(h).
\]
For fixed $h$, both $R_r(h)$ and $C_r(h)$ are multiplicative in $r$.
For every $\ell\ge1$,
\begin{equation}\label{root}
 R_{p^\ell}(h)\le 2k\,p^{\ell-\lceil \ell/k\rceil}.
\end{equation}
If $p^\ell\mid h$ the count is exactly $p^{\ell-\lceil \ell/k\rceil}$.
Otherwise a solution forces $v_p(h)=kj<\ell$. On writing $v=p^ju$
we obtain a unit equation modulo $p^{\ell-kj}$. It has at most $2k$
roots by the structure of the unit group modulo prime powers
(cyclic for odd primes, and with at most one additional factor of
order two for powers of two). Each unit root has $p^{(k-1)j}$ lifts
for $u$ modulo $p^{\ell-j}$. Since $(k-1)j\le \ell-\lceil \ell/k\rceil$,
\eqref{root} follows.

Now $|C_{p^\ell}(h)|\le R_{p^\ell}(h)+R_{p^{\ell-1}}(h)$, where $R_1(h)=1$.
Consequently
\[
 \sum_{\ell\ge1}\frac{|C_{p^\ell}(h)|}{p^{\ell(1+\xi)}}
 \lesssim_k\sum_{\ell\ge1}p^{-\lceil \ell/k\rceil-\ell\xi}
 \lesssim_{k,\xi} p^{-1-\xi}.
\]
The Euler product bounds $\sum_{r\ge1}|C_r(h)|r^{-1-\xi}$ uniformly in
$h$. Restrict to $r\le X$ to finish.
\end{proof}

\subsection{Rational approximation}

Fix a nonnegative $w\in C_c^\infty((1/2,3))$ with $w\ge1$ on $[1,2]$.
Take $\widehat f(\alpha)=\sum_n f(n)e(-n\alpha)$ on $\T=\R/\Z$. Set
\[
 m_N(\alpha)=\sum_{m\ge1}w(m/N)e(-\alpha m^k),\qquad
 V(u)=\int_{\R}w(x)e(-ux^k)\dd x .
\]

We use a smooth majorant only in this section. Indeed,
$w\ge1$ on $[1,2]$ and Fourier inversion give
\begin{equation}\label{smooth}
 L_N\le \sum_{m\ge1} w(m/N)|(E+m^k)\cap F|
      =\int_\T m_N(\alpha)\widehat{\E}(\alpha)
                  \overline{\widehat{\F}(\alpha)}\dd\alpha .
\end{equation}
On the support of $w$, the derivative of $x^k$ is bounded away
from zero. Integrating by parts twice yields
$|V(u)|\lesssim_{k,w}(1+|u|)^{-2}$. For a multiplier $M$ put
\[
 K(h)=\int_{\T}M(\alpha)e(h\alpha)\dd\alpha .
\]
By Plancherel and the Cauchy--Schwarz inequality, the absolute value
of the pairing is at most $\norm M_\infty P^{1/2}$. Alternatively,
expanding the Fourier transforms expresses the pairing as
$\sum_{u\in E,v\in F}K(v-u)$. We conclude that
\begin{equation}\label{twonorm}
 \left|\int_\T M\widehat\E\,\overline{\widehat\F}\dd\alpha\right|
 \le\min\{\norm M_\infty P^{1/2},\norm K_\infty P\}.
\end{equation}

Assume $N$ is sufficiently large, as bounded $N$ can be covered by
\eqref{trivial}. Let $B=\lfloor N^{1/8}\rfloor$ and set
\[
 \mathfrak M(c,r)=
 \{\alpha\in\T:\dist{\alpha-c/r}\le 2B/N^k\},
 \qquad 1\le r\le B,\quad (c,r)=1,
\]
where $\dist{x}$ denotes the distance to the nearest integer.
Let $\mathfrak M$ denote the union of these arcs and
$\mathfrak m=\T\setminus\mathfrak M$. The arcs are disjoint since
$4B/N^k<B^{-2}$ and distinct reduced fractions are separated by
at least $B^{-2}$ on $\T$.

\begin{lemma}\label{approx}
Let $\sigma=2^{1-k}/16$. For $\alpha=c/r+\gamma\in\mathfrak M(c,r)$
with $|\gamma|\le2B/N^k$,
\begin{equation}\label{majorapprox}
 m_N(\alpha)=NG(c,r)V(N^k\gamma)+O_{k,w}(B^2).
\end{equation}
Moreover,
\begin{equation}\label{minorsup}
 \sup_{\alpha\in\mathfrak m}|m_N(\alpha)|\lesssim_{k,w}N^{1-\sigma}.
\end{equation}
\end{lemma}
\begin{proof}
On a major arc write $g(u)=w(u/N)e(-\gamma u^k)$. Comparing the
sum on each residue class with its integral gives
\[
 \left|\sum_{m\equiv v\bmod r}g(m)-\frac1r\int_\R g(u)\dd u\right|
 \le\int_\R |g'(u)|\dd u\lesssim_{k,w} 1+N^k|\gamma|.
\]
For the first inequality, partition the real line into intervals
$[m,m+r)$ with $m\equiv v\bmod r$ and integrate the bound
$|g(m)-g(u)|\le\int_m^{m+r}|g'(t)|\dd t$ on each interval.
Since $\int g=N V(N^k\gamma)$, multiplication by $e(-cv^k/r)$
and summation over $v\bmod r$ give
\[
 m_N(c/r+\gamma)=NG(c,r)V(N^k\gamma)
       +O_{k,w}\big(r(1+N^k|\gamma|)\big).
\]
The error is $O_{k,w}(B^2)$, proving \eqref{majorapprox}.

For $\alpha\in\mathfrak m$ Dirichlet's approximation theorem with
$Q_0=\lfloor N^k/B\rfloor$ gives a reduced $c/r$ such that
\[
 1\le r\le Q_0,\qquad
 |\alpha-c/r|\le\frac1{rQ_0}\le \min\{r^{-2},2B/N^k\}.
\]
We must have $r>B$. For $N/2\le X\le3N$, Weyl's inequality
\cite[Lemma~2.4]{Vaughan} yields, for any $\zeta>0$,
\[
 \left|\sum_{1\le m\le X}e(-\alpha m^k)\right|
 \lesssim_{k,\zeta} N^{1+\zeta}
 (r^{-1}+N^{-1}+rN^{-k})^{2^{1-k}}
 \lesssim_{k,\zeta} N^{1+\zeta}B^{-2^{1-k}} .
\]
Partial summation against $w(m/N)$ gives the same bound for
$|m_N(\alpha)|$ with an additional constant depending on $w$.
Taking $\zeta=\sigma$ and using $B\asymp N^{1/8}$ proves
\eqref{minorsup}.
\end{proof}

\subsection{Proof of Proposition~\ref{fourier}}
For $Q\in\dy$, $Q\le B$, put
\[
 M_Q(\alpha)=N\sum_{\substack{Q\le r<2Q\\r\le B}}\
 \sum_{c\bmod r}^{*}G(c,r)
 V\big(N^k(\alpha-c/r)\big)\ind_{\mathfrak M(c,r)}(\alpha).
\]
Here $\alpha-c/r$ denotes the representative in $[-1/2,1/2)$.
By Lemma~\ref{approx} and disjointness,
\begin{equation}\label{decomp}
 m_N=\sum_{\substack{Q\in\dy\\Q\le B}}M_Q+\mathcal E_N,\qquad
 \norm{\mathcal E_N}_{\infty}\lesssim_k N^{1-\sigma}.
\end{equation}
We suppress dependence on the fixed function $w$. At any given
frequency at most one term in $M_Q$ is nonzero. By Lemma~\ref{complete},
\begin{equation}\label{multbound}
 \norm{M_Q}_{L^\infty(\T)}\lesssim_k NQ^{-1/k}.
\end{equation}
To estimate the kernel $K_Q$, first change variables
$u=N^k(\alpha-c/r)$ on each arc. Since $h\in\Z$,
\begin{align*}
 &\int_{\mathfrak M(c,r)}
 V\big(N^k(\alpha-c/r)\big)e(h\alpha)\dd\alpha\\
 &\hspace{18mm}=N^{-k}e(ch/r)
 \int_{-2B}^{2B} V(u)e(hu/N^k)\dd u .
\end{align*}
The last integral is independent of $c,r$. Thus
\begin{equation}\label{kernelidentity}
 K_Q(h)=N^{1-k}\left(\int_{-2B}^{2B} V(u)e(hu/N^k)\dd u\right)
     \sum_{\substack{Q\le r<2Q\\r\le B}} C_r(h).
\end{equation}
This identity retains the cancellation among the reduced numerators.
Since $V$ is integrable, Lemma~\ref{complete} gives
\begin{equation}\label{kernelbound}
 \norm{K_Q}_{\ell^\infty(\Z)}
 \lesssim_{k,\xi}N^{1-k}Q^{1+\xi}.
\end{equation}
Combining \eqref{twonorm}, \eqref{multbound} and \eqref{kernelbound},
we see that for $0<\theta<1$,
\begin{align*}
 \left|\int_\T M_Q\widehat{\E}\,\overline{\widehat{\F}}\dd\alpha\right|
 &\lesssim_{k,\xi}\min\{NQ^{-1/k}P^{1/2},N^{1-k}Q^{1+\xi}P\}\\
 &\le N^{1-k\theta}P^{(1+\theta)/2}
       Q^{(1+\xi)\theta-(1-\theta)/k}.
\end{align*}
For a gain when $P<N^{2k}$ we need $(1+\theta)/2>s$.
For summability over $Q$ the exponent of $Q$ must be negative.
Both requirements hold for
\[
 \frac1{2k-1}<\theta<\frac1{k+1+k\xi}.
\]
Set $\theta=2/(3k)$ and $\xi=1/8$. Then
\[
 (1+\xi)\theta-(1-\theta)/k
  =-\frac{3k-8}{12k^2}<0,\qquad
 N^{1-k\theta}P^{(1+\theta)/2}=N^{1/3}P^{1/2+1/(3k)} .
\]
Summation over $Q$ gives the first term in \eqref{analytic}.
By \eqref{twonorm} and \eqref{decomp}, the contribution of
$\mathcal E_N$ is bounded by a constant times $N^{1-\sigma}P^{1/2}$.
Substituting both bounds into \eqref{smooth} proves
Proposition~\ref{fourier}. \hfill$\square$

\subsection{Proof of Proposition~\ref{twoscale}}
Combining Propositions~\ref{walk} and~\ref{fourier}, we obtain
\begin{align*}
 L_N\lesssim_{k,\eps}{}&(NP)^{1/2}+N^{1/3}P^{1/2+1/(3k)}\\
 &+\min\{N^\eps P^{(k+1)/(2k)},N^{1-\sigma}P^{1/2}\}.
\end{align*}
The exponents of $P$ satisfy
\[
 \frac23\cdot\frac{k+1}{2k}+\frac13\cdot\frac12
 =\frac12+\frac1{3k}.
\]
Taking $\eps=\sigma/2$ gives
\begin{align*}
 &\min\{N^\eps P^{(k+1)/(2k)},N^{1-\sigma}P^{1/2}\}\\
 &\qquad\le (N^\eps P^{(k+1)/(2k)})^{2/3}
              (N^{1-\sigma}P^{1/2})^{1/3}
 =N^{1/3}P^{1/2+1/(3k)}.
\end{align*}
Hence
\begin{equation}\label{noloss}
 L_N\lesssim_k (NP)^{1/2}+ N^{1/3}P^{1/2+1/(3k)}.
\end{equation}

To recover decay about both scales, use \eqref{trivial} and
\eqref{noloss} together. With $\delta=1/2+1/(3k)-s$,
\begin{align*}
 \frac{L_N}{N^{1-s}P^s}
 &\lesssim_k\min\left\{\left(\frac PN\right)^{1-s},
                  \left(\frac NP\right)^\beta\right\}\\
 &\quad+\min\left\{\left(\frac P{N^{2k}}\right)^\delta,
                  \left(\frac{N^{2k}}P\right)^\beta\right\}.
\end{align*}
Indeed, for $P<N$ use $L_N\le P$, for $P>N^{2k}$ use
$L_N\le NP^{1/2}$, and in between use \eqref{noloss}.
Since $0<\delta\le\min\{\beta,1-s\}$, this proves
\eqref{two}. \hfill$\square$

\medskip
The following two summations will be used separately.

\begin{lemma}\label{geo}
For every $\gamma>0$ we have
\begin{equation}\label{geom}
 \sup_{P\ge1}\sum_{N\in\dy} W_N(P)^\gamma
 +\sup_{N\ge1}\sum_{h\ge0} W_N(2^h)^\gamma<\infty.
\end{equation}
\end{lemma}
\begin{proof}
For $a_0>0$ and $z\in\R$ the geometric series on either side
of $\lfloor z\rfloor$ give
\[
 \sum_{n\in\Z}2^{-a_0|n-z|}\le\frac{2}{1-2^{-a_0}} .
\]
By definition,
\[
 W_N(P)^\gamma\lesssim_\gamma
 \sum_{r\in\{1,2k\}}2^{-\delta\gamma|\log_2P-r\log_2N|}.
\]
For the first sum in \eqref{geom} put $N=2^n$ and use the centers
$z=(\log_2P)/r$. For the second put $P=2^h$ and use
$z=r\log_2N$. Both bounds are uniform in the centers.
\end{proof}

\section{Fractional integration}\label{sum}

We prove Theorem~\ref{frac}. By \eqref{parity}, it suffices to work
with $I=I_{k,\lambda}$. Write
\[
 t=1-\lambda,\qquad x=1/p,\qquad y=1/q'.
\]
The scaling condition \eqref{scale} becomes $x+y\ge1+t/k$.
The two side conditions for restricted weak type become $x,y\ge t$.

\subsection{Necessary conditions}

First take $f=\ind_{[1,2M^k]\cap\Z}$, where $M\in\NN$. For
$M^k<n\le 2M^k$ we have
\[
 If(n)\ge\sum_{m=1}^{M}m^{-\lambda}\ge M^t .
\]
Restricted weak type implies $M^{t+k/q}\lesssim M^{k/p}$ for every
$M$, whence $x+y\ge1+t/k$.

Next, $I\delta_0$ has value $m^{-\lambda}$ at $m^k$ for $m\ge1$.
Its weak $\ell^q$ norm is at least a constant times $M^{1/q-\lambda}$
by testing the first $M$ such values. Thus $1/q\le\lambda$.
For finite $q$, strong type requires
$\sum_{m\ge1}m^{-\lambda q}<\infty$, so $1/q<\lambda$.
For $q=\infty$ the last condition is automatic.

Finally, take $E_M=\{-m^k:1\le m\le M\}$. Since
$I\ind_{E_M}(0)\ge M^t$, restricted weak type forces $x\ge t$.
If $x=t$, put $f_M(-m^k)=m^{-t}$ for $1\le m\le M$ and set
$f_M=0$ elsewhere. Then
\[
 If_M(0)=\sum_{m=1}^M\frac1m,\qquad
 \norm{f_M}_p=\left(\sum_{m=1}^M\frac1m\right)^t .
\]
Every weak $\ell^q$ norm dominates a single value in absolute value.
Since $t<1$, weak type fails when $x=t$.

\subsection{Summation for fixed sets}\label{fixedsets}

For $g\ge0$ and $1<q\le\infty$ we use
\begin{equation}\label{weaktest}
 \norm g_{\ell^{q,\infty}}\asymp_q
 \sup_{0<|F|<\infty}|F|^{-1/q'}\sum_{n\in F}g(n).
\end{equation}
One inequality follows by testing subsets of level sets. The reverse
follows by summing $g^*(j)\le j^{-1/q}\norm g_{\ell^{q,\infty}}$
over $j\le|F|$. For $q=\infty$ use singletons. Scaling forces $q>1$.

For a real number $u$ put $u_+=\max(u,0)$ and let
\[
 d=(1-t/s)_+=\max\{0,1+t/k-2t\}.
\]
For nonempty finite sets $E,F$ we claim that
\begin{equation}\label{sets}
 \pair{I\E}{\F}\lesssim_{k,t}P^t a^d.
\end{equation}
Positivity and the partition into dyadic intervals give
\begin{equation}\label{dyad}
 \pair{I\E}{\F}
 =\sum_{N\in\dy}\sum_{N\le m<2N}m^{t-1}|(E+m^k)\cap F|
 \le\sum_{N\in\dy} N^{t-1}L_N .
\end{equation}

\smallskip\noindent
\emph{Case 1. $0<t\le s$.}
Use $L_N\le Na$ and Proposition~\ref{twoscale}. With $\theta=t/s$,
\begin{align*}
 N^{t-1}L_N
 &\lesssim_k N^{t-1}(Na)^{1-\theta}
          \big(N^{1-s}P^s W_N(P)\big)^\theta\\
 &=N^{t-s\theta}a^{1-\theta}P^{s\theta}W_N(P)^\theta
 =a^{1-t/s}P^t W_N(P)^{t/s}.
\end{align*}
By the first estimate of Lemma~\ref{geo}, the sum is bounded by
a constant times $a^{1-t/s}P^t$, including when $t=s$.

\smallskip\noindent
\emph{Case 2. $s<t<1$.}
Use $L_N\le P$ with $\theta=(1-t)/(1-s)$. We obtain
\begin{align*}
 N^{t-1}L_N
 &\lesssim_k N^{t-1}P^{1-\theta}
           \big(N^{1-s}P^s W_N(P)\big)^\theta\\
 &= N^{t-1+(1-s)\theta}P^{1-(1-s)\theta}W_N(P)^\theta
 =P^t W_N(P)^{(1-t)/(1-s)} .
\end{align*}
Lemma~\ref{geo} again gives \eqref{sets}, since $d=0$.

Under the restricted weak type conditions we have
$x-t,y-t\ge0$ and $x+y-2t\ge d$. Thus
\[
 |E|^x|F|^y=P^t|E|^{x-t}|F|^{y-t}
 \ge P^t a^{x+y-2t}\ge P^t a^d.
\]
Equations \eqref{sets} and \eqref{weaktest} now give
$\norm{I\E}_{\ell^{q,\infty}}\lesssim |E|^{1/p}$.
This proves part~(3) of Theorem~\ref{frac}.

\subsection{From sets to functions}\label{ranks}
Let $1\le r<\infty$ and let $f\ge0$ have finite support. Arrange its
positive values in nonincreasing order, resolving ties arbitrarily,
and enumerate the remaining sites of $\Z$ after them. Write $f^*(j)$
for the value at rank $j$, starting at $j=1$. Let $E_i$ consist of the
sites of ranks $2^i,\ldots,2^{i+1}-1$. Set $u_i=2^{i/r}f^*(2^i)$.
Then
\begin{equation}\label{rank}
 f\le\sum_{i\ge0}2^{-i/r}u_i\ind_{E_i},\qquad
 |E_i|=2^i,\qquad\norm u_{\ell^r}\lesssim_r\norm f_{\ell^r}.
\end{equation}
Indeed $u_0^r=f^*(1)^r$ and, for $i\ge1$,
\[
 u_i^r=2^i f^*(2^i)^r
 \le 2\sum_{j=2^{i-1}}^{2^i-1}f^*(j)^r .
\]
The intervals in the last expression are disjoint as $i$ varies.
For another sequence $g\ge0$ write $F_j,v_j$ for its corresponding
sets and coefficients with exponent $q'$. Applying \eqref{rank}
with $r=p$ for $f$ and $r=q'$ for $g$ gives, for every positive
linear operator $S$,
\begin{equation}\label{rankpair}
 \pair{Sf}{g}\le
 \sum_{i,j\ge0}2^{-ix-jy}u_iv_j\pair{S\ind_{E_i}}{\ind_{F_j}}.
\end{equation}
We use this inequality for both $I$ and $T_N$.

\subsection{Strong type on and off the scaling line}
Suppose $x,y>t$ and $x+y\ge1+t/k$. For nonnegative finitely supported
$f,g$, \eqref{rankpair} and \eqref{sets} yield
\[
 \pair{If}{g}\lesssim_{k,t}
 \sum_{i,j\ge0}u_iv_j2^{-(x-t)i-(y-t)j+d\min(i,j)} .
\]
For $i\le j$ the exponent is
$-(x+y-2t-d)i-(y-t)(j-i)\le-(y-t)(j-i)$.
For $j<i$ it is at most $-(x-t)(i-j)$. Set
$\tau=\min\{x-t,y-t\}>0$ and extend $u,v$ by zero to negative indices.
H\"older's inequality and $\ell^{q'}\subseteq\ell^{p'}$ give
\begin{align*}
 \pair{If}{g}
 &\lesssim\sum_{h\in\Z}2^{-\tau|h|}\sum_{i\in\Z}u_i v_{i+h}\\
 &\le\sum_{h\in\Z}2^{-\tau|h|}\norm u_p\norm v_{p'}
 \lesssim_\tau\norm u_p\norm v_{q'}
 \lesssim_{p,q,\tau}\norm f_p\norm g_{q'}.
\end{align*}
By duality this proves part~(1) for finite inputs, also when
$q=\infty$ by testing singletons.

\subsection{Weak type on the output boundary}
It remains to handle $y=t$, $x>t$ and $x\ge t+d$.
Fix a finite nonempty $F$. When $x>t+d$, \eqref{sets} and \eqref{rank}
give
\[
 |F|^{-t}\pair{If}{\F}\lesssim
 \sum_{i\ge0} u_i 2^{-(x-t-d)i}\lesssim\norm f_p .
\]

The remaining case is $x=t+d>t$. Then $0<t<s$ and
\[
 x=1+t-t/s=1-(1-1/k)t,\qquad y=t .
\]
The previous geometric sum loses its decay at this pair. We keep
both the scale and the size of the input set until the last step.
Write $|F|=2^j$ with $j\in\R$, $N=2^n$ and $|E_i|=2^i$. Put
\[
 X=n-j+(1/s-1)i,\qquad Y_r=i+j-rn\quad(r=1,2k).
\]
Since $1-x=t(1/s-1)$ and $s-x=(t-s)(1/s-1)$, the two estimates
$L_N(E_i,F)\le N|E_i|$ and \eqref{two} give
\begin{equation}\label{corner}
 \frac{N^{t-1}L_N(E_i,F)}{2^{ix}|F|^t}
 \lesssim_k \min\{2^{tX},\,2^{(t-s)X} W_N(2^{i+j})\}.
\end{equation}
When $X\le0$ take the first bound and when $X>0$ take the second
with $W_N\le2$. The minimum is at most $2\cdot2^{-\min(t,s-t)|X|}$.
Taking the geometric mean with weights $1-t/s$ and $t/s$ in
\eqref{corner} also bounds the minimum by $W_N(2^{i+j})^{t/s}$.
As $W_N(2^{i+j})=\sum_{r\in\{1,2k\}}2^{-\delta|Y_r|}$, the geometric
mean of the two resulting estimates is bounded by a constant times
\[
 \sum_{r\in\{1,2k\}}2^{-\omega(|X|+|Y_r|)},\qquad
 \omega=\tfrac12\min\{t,s-t,\delta t/s\}>0.
\]

For each $r$ the affine map $(n,i)\mapsto(X,Y_r)$ has linear part
\[
 \begin{pmatrix}1&1/s-1\\-r&1\end{pmatrix},
 \qquad \det=1+r(1/s-1)>0.
\]
Its inverse has norm bounded in terms of $k$. If $(n_0,i_0)$ is the
real preimage of $(0,0)$, then
$|X|+|Y_r|\gtrsim_k |n-n_0|+|i-i_0|$.

Consequently, for some $c_k>0$ independent of $j$,
\[
 \sum_{i,n\ge0}2^{-\omega(|X|+|Y_r|)}
 \le\left(\sum_{n\in\Z}2^{-c_k\omega|n-n_0|}\right)
    \left(\sum_{i\in\Z}2^{-c_k\omega|i-i_0|}\right)
 \lesssim_{k,t}1 .
\]
Using \eqref{rank}, \eqref{dyad} and \eqref{corner}, we conclude that
\[
 |F|^{-t}\pair{If}{\F}
 \le\sum_{i,n\ge0}u_i\frac{(2^n)^{t-1}L_{2^n}(E_i,F)}{2^{ix}|F|^t}
 \lesssim_{k,t}\norm u_\infty\le C_{k,t,p}\norm f_p .
\]
Equation \eqref{weaktest} gives the weak bound for $y=t$. For $y>t$
it follows from part~(1). Finally, apply the estimates to
$|f|\ind_{[-M,M]}$ and let $M\to\infty$. Positivity and monotone
convergence extend the bounds to all $f\in\ell^p$ and give absolute
convergence at each site. Equation \eqref{parity} transfers the estimates
to $J_{k,\lambda}$. This completes the proof of Theorem~\ref{frac}.
\hfill$\square$

\section{Sharp finite averages}\label{avsec}

We now prove Theorem~\ref{av}. For fixed sets, the first sum in
Lemma~\ref{geo} controlled the fractional integral. For fixed $N$,
we shall use the second sum to obtain a strong type estimate.

\subsection{The central estimate}
Recall that $p_k=q_k'=1/s<2$. Let $f,g$ be nonnegative finitely
supported sequences. Applying \eqref{rankpair} with $p=q'=p_k$ gives
\begin{align*}
 \pair{T_Nf}{g}
 &\le\sum_{i,j\ge0}2^{-s(i+j)}u_i v_j L_N(E_i,F_j)\\
 &\lesssim_k N^{1-s}\sum_{i,j\ge0} u_iv_j W_N(2^{i+j})\\
 &=N^{1-s}\sum_{h\ge0} W_N(2^h)\sum_{i=0}^h u_i v_{h-i}.
\end{align*}
Here $|E_i||F_j|=2^{i+j}$, so the power of the product of the
cardinalities in \eqref{two} cancels exactly. By Cauchy--Schwarz,
\[
 \sup_{h\ge0}\sum_{i=0}^{h}u_i v_{h-i}
 \le\norm u_2\norm v_2
 \le\norm u_{p_k}\norm v_{p_k}
 \lesssim_k\norm f_{p_k}\norm g_{p_k}.
\]
Lemma~\ref{geo} with $\gamma=1$, positivity and duality yield
\begin{equation}\label{fixedscale}
 \norm{T_N}_{\ell^{p_k}\to\ell^{q_k}}\lesssim_k N^{1-s}.
\end{equation}
For the sharp cutoff at $N$ the last dyadic interval may be incomplete.
By positivity it is bounded by the corresponding full interval, so
\[
 |A_{k,N}f(n)|\le\frac1N
 \sum_{\substack{M\in\dy\\M\le N}}T_M|f|(n).
\]
Using \eqref{fixedscale} and $1-s>0$, we get
\begin{equation}\label{central}
 \norm{A_{k,N}}_{\ell^{p_k}\to\ell^{q_k}}
 \lesssim_k N^{-1}\sum_{\substack{M\in\dy\\M\le N}} M^{1-s}
 \lesssim_k N^{-s}.
\end{equation}

\subsection{Interpolation and sharpness}
\subsubsection{The upper bound}
Translation invariance of the counting measure and distinctness of
the $N$ shifts imply
\[
 \norm{A_{k,N}}_{1\to1}\le1,\qquad
 \norm{A_{k,N}}_{\infty\to\infty}\le1,\qquad
 \norm{A_{k,N}}_{1\to\infty}\le N^{-1}.
\]
Use coordinates $(x,y)=(1/p,1/q')$. The region $p\le q$ is the
triangle with vertices $U=(1,0)$, $V=(0,1)$ and $W=(1,1)$.
The three preceding estimates have decay exponents $0,0,1$ at
$U,V,W$, respectively. At $S=(s,s)$ the exponent is $s$ by
\eqref{central}. Since $k(2s-1)=s$, Riesz--Thorin interpolation
on the three triangles gives decay exponents
\[
 \begin{cases}
 k(x+y-1),& (x,y)\in\triangle UVS,\\
 y,& (x,y)\in\triangle UWS,\\
 x,& (x,y)\in\triangle VWS .
 \end{cases}
\]
On each triangle the indicated affine function agrees at all three
vertices with the minimum of $k(x+y-1),x,y$. It is therefore the
minimum throughout that triangle. This proves the upper bound in
\eqref{norm}.

\subsubsection{The lower bound}
We give a separate test for each of the three powers of $N$.
Since $A_{k,N}\delta_0$ has value $N^{-1}$ at $N$ distinct sites,
\[
 \norm{A_{k,N}\delta_0}_q=N^{-1+1/q}=N^{-1/q'}.
\]
For $E_N=\{-m^k:1\le m\le N\}$, we have
$A_{k,N}\ind_{E_N}(0)=1$ and $\norm{\ind_{E_N}}_p=N^{1/p}$.
This yields a lower bound of $N^{-1/p}$. Finally, for
$B_N=[1,2N^k]\cap\Z$ the output $A_{k,N}\ind_{B_N}$ equals one on
$[N^k+1,2N^k]\cap\Z$. Hence
\[
 \frac{\norm{A_{k,N}\ind_{B_N}}_q}{\norm{\ind_{B_N}}_p}
 \ge\frac{N^{k/q}}{(2N^k)^{1/p}}
 =2^{-1/p}N^{-k(1/p-1/q)}.
\]
Taking the largest of these three lower bounds proves \eqref{norm}
and completes the proof of Theorem~\ref{av}. \hfill$\square$

\par\penalty-100\relax
\begin{samepage}
\begin{corollary}\label{conjugate}
\upshape
For $1\le p\le2$ and $N\in\NN$,
\[
 \norm{A_{k,N}}_{\ell^p\to\ell^{p'}}
 \asymp_{k,p}
 \begin{cases}
 N^{-1/p},&1\le p\le (2k-1)/k,\\[3pt]
 N^{-k(2/p-1)},&(2k-1)/k\le p\le2 .
 \end{cases}
\]
\end{corollary}
\begin{proof}
In \eqref{norm} set $q=p'$. The exponent is the smaller of
$1/p$ and $k(2/p-1)$, and these are equal precisely at $p=(2k-1)/k$.
\end{proof}
\end{samepage}

\end{document}